\documentclass[letterpaper, 10 pt, conference]{ieeeconf}
\IEEEoverridecommandlockouts

\usepackage{cite}
\usepackage[utf8]{inputenc}
\usepackage{amsmath}
\usepackage{mathrsfs}
\usepackage{mathtools}
\usepackage{amssymb}
\usepackage{dsfont}
\usepackage{color}
\usepackage{comment}
\usepackage{float}
\usepackage{graphicx}
\usepackage{bernsteinStyle}
\usepackage{float}
\usepackage{tikz}
\usepackage{booktabs}
\usepackage{pgfplots}
\usepackage{array}
\usepackage{bm}
\usepackage{makecell}
\usepackage{url}
\newcolumntype{C}[1]{>{\centering\let\newline\\\arraybackslash\hspace{0pt}}m{#1}}

\allowdisplaybreaks

\newcounter{example}

\usepackage{array}

\title{Longitudinal Flight-Control Testing of a Fixed-Wing Vehicle \\ Using Predictive Cost Adaptive Control}

\author{Riley J. Richards, Karl Simon, Michael Suh, and Dennis S. Bernstein%
\thanks{Riley J. Richards and Dennis S. Bernstein are with the Department of Aerospace Engineering, University of Michigan, Ann Arbor, MI, USA. {\tt\small \{rileyric,  dsbaero\}@umich.edu}}
\thanks{Karl Simon and Michael Suh are with the Naval Air Warfare Center Aircraft Division, Patuxent River, MD. {\tt\small \{karl.p.simon2,  michael.a.suh\}.civ@us.navy.mil}}
\thanks{NAVAIR Public Release 2026-0850. Distribution A – “Approved for public release; distribution is unlimited.”}
}

\begin{document}
\maketitle

\begin{abstract}
Autopilots for fixed-wing aircraft are typically designed based on linearized aerodynamic models consisting of stability and control derivatives obtained from wind-tunnel testing.
The resulting local controllers are then pieced together using gain scheduling.
For applications where the aerodynamics are unmodeled, the present paper proposes an autopilot based on predictive cost adaptive control (PCAC).
As an indirect adaptive control extension of model predictive control, PCAC uses recursive least squares (RLS) with variable-rate forgetting for online, closed-loop system identification.
At each time step, RLS-based system identification updates the coefficients of an input-output model whose order is specified by the user.
For MPC, the receding-horizon optimization is performed by solving a quadratic program at each iteration.
The present paper experimentally investigates the performance of PCAC for fixed-wing aircraft without using any prior aerodynamic model or offline data collection.
\end{abstract}

\section{Introduction}

A fundamental necessity for autonomous atmospheric flight vehicles is a reliable autopilot for controlling the attitude and flight path. 
For a fixed-wing vehicle, stability and control derivatives are typically determined through wind-tunnel testing or computational modeling over a range of Mach number, angle of attack, and sideslip angle.
This modeling data is then used to develop an autopilot based on gain scheduling, feedback linearization, or dynamic inversion
\cite{tewari2011advanced,stengel2}.
In practice, however, the aerodynamics of an aircraft may be too expensive to model with high accuracy or may change due to atmospheric conditions, such as icing, as well as damage.
This possibility motivates the need to develop an adaptive autopilot that can learn and respond to unknown, changing conditions \cite{hovakimyan2010,lavretsky2012robust,Ansari2017GTM}.
The present paper introduces a novel adaptive autopilot for fixed-wing aircraft based on model predictive control (MPC).
MPC is widely viewed as the most effective modern control technique, due to its ability to enforce state and control constraints in both linear and nonlinear systems through receding-horizon optimization 
\cite{kwon2006receding,camacho2013model,eren2017model,MPCbook}.

As its name suggests, MPC requires a model for optimization.
In the absence of a reliable model, data-driven techniques can be used to update the plant model during operation  
\cite{waardeinform,islam2021data,allgowerlearning2022}.
In effect, data-driven techniques perform closed-loop system identification, at least to a level of accuracy that is sufficient for the feedback controller to achieve desired closed-loop performance.
The interplay between system identification and control is a fundamental, longstanding problem in control theory
\cite{feldbaum,hjalmarsson1994,forssell1999closed,filatov,mesbahMPCdual2}.

To develop an adaptive autopilot for fixed-wing aircraft, the present paper focuses on predictive cost adaptive control (PCAC) \cite{islamPCAC,tamACC2021}, which is an indirect adaptive control extension of MPC.
In particular, PCAC is an extension of generalized predictive control (GPC) \cite{ClarkeGPC1,ClarkeGPC2,Bitmead:90,Mosca:95,MoonClark}, which uses MPC with online, closed-loop system identification.
More specifically, PCAC extends GPC by using quadratic programming to enforce output constraints as well as VRF to accelerate the ability of RLS to identify a model as required at startup or in response to system changes.
Unlike data-driven MPC \cite{allgowerlearning2022}, PCAC does not require offline data.
Instead, PCAC performs online, closed-loop system identification using recursive least squares (RLS) with variable-rate forgetting (VRF) \cite{islam2019recursive,adamRLS2020,ankitRLS2020,nimaFTest,RileyVRFACC26}.
PCAC relies on self-generated excitation for system identification and thus requires no probing input for augmenting persistency as in dual control \cite{mesbahMPCdual2}.
PCAC has been applied to atmospheric flight control \cite{rileyQCACC2025,rileyScitech2025,aseemF162026JGCD} with experimental results reported in \cite{rezaMSSP,PCACRijkeACC2025,rileyQCACC2025}.

The objective of the present paper is to investigate the performance of PCAC as a data-driven autopilot for an aircraft with unmodeled kinematics, dynamics, and aerodynamics.
In particular, PCAC is implemented as a cold-start indirect adaptive controller, where the plant model order is specified as a hyperparameter, but otherwise no plant model is assumed to be available.
The identified model updated by RLS is linear, and thus it is suitable for modeling the aircraft dynamics near trim.
In practice, an autopilot designed to operate over a wide range of flight conditions depends on gain scheduling of multiple linear controllers.
The goal of this study is to investigate, via experimental implementation, the viability and potential performance of PCAC under conditions of high uncertainty, in effect, no prior modeling information, without the need for gain scheduling.

\section{Review of Predictive Cost Adaptive Control}

\begin{figure} [h!]
    \centering
    \vspace{-0.1in}
    \resizebox{\columnwidth}{!}{%
    \includegraphics{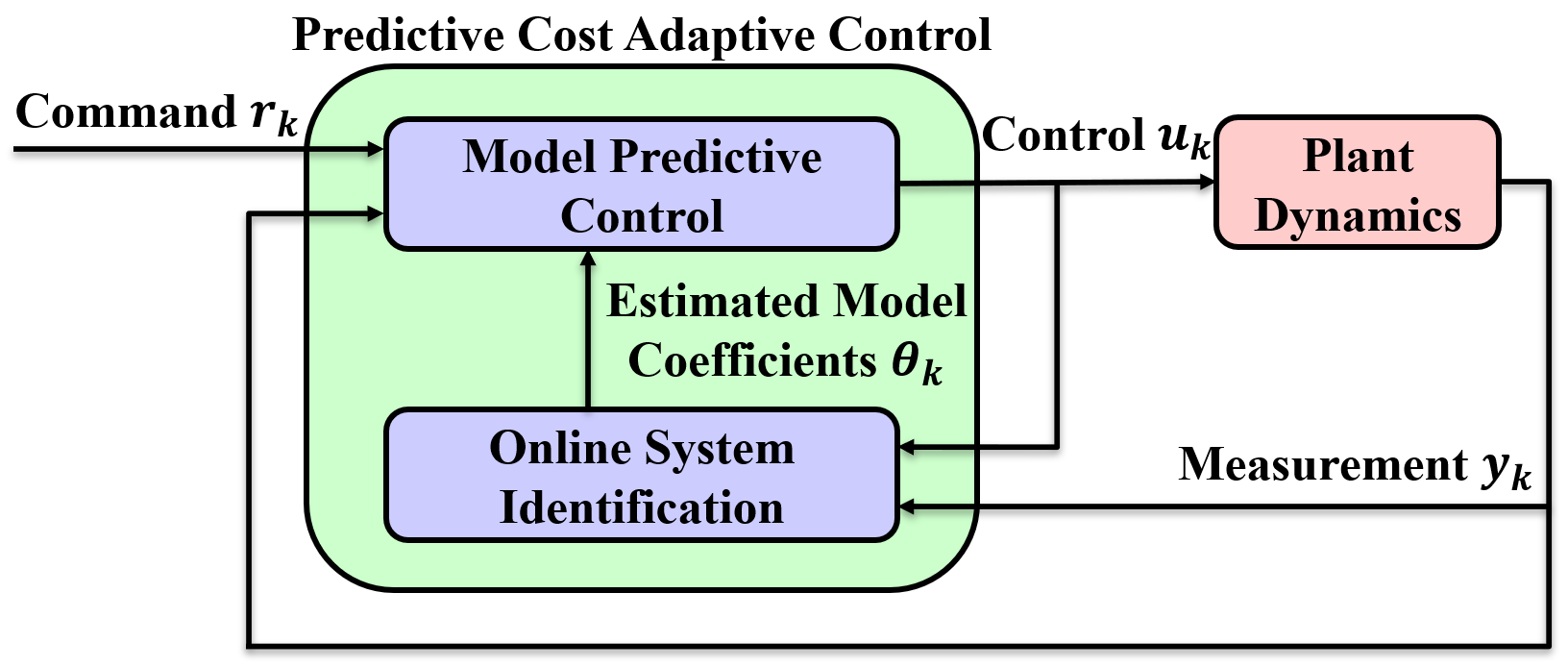}
    }
    \vspace{-0.3in}
    \caption{PCAC block diagram. 
    The online, closed-loop system identification is based on recursive least squares (RLS) with variable-rate forgetting (VRF). The model predictive control (MPC) algorithm, which is based on quadratic programming (QP), uses the estimated model coefficients ${{\theta}}_k$ to form a block-observable canonical form (BOCF) state-space model, which is used by QP to determine the control input ${u}_k.$}
    \label{PCAC_BD}
    \vspace{-0.1in}
\end{figure}

As shown in Figure \ref{PCAC_BD}, PCAC combines online identification  with output-feedback MPC. 
The PCAC algorithm is presented in this section.
Subsection \ref{subsec:ID} describes the technique used for online identification, namely, RLS with variable-rate forgetting based on the F-test \cite{mohseni2022recursive}.
Subsection \ref{subsec:bocf} presents the block observable canonical form (BOCF), which is used to represent the input-output dynamics model as a state space model whose state is given explicitly in terms of inputs, outputs, and model-coefficient estimates.
Subsection \ref{subsec:MPC} reviews the MPC technique for receding-horizon optimization.

\subsection{Online Identification Using Recursive Least Squares with Variable-Rate Forgetting
Based on the F-Test} \label{subsec:ID}

Let $\hat n\ge 0$ and, for all $k\ge 0,$ let $\hat{F}_{1,k},\hdots, \hat{F}_{\hat n,k}\in\BBR^{p\times p}$ and $\hat{G}_{1,k},\hdots, \hat{G}_{\hat n,k}\in\BBR^{p\times m}$ be the coefficient matrices to be estimated using RLS.
Furthermore, let $\hat y_k\in\BBR^p$ be an estimate of $y_k$ defined  by
\begin{equation}
\hat y_k\isdef -\sum_{i=1}^{\hat n}  \hat{F}_{i,k}   y_{k-i} + \sum_{i=1}^{\hat n} {\hat{G}}_{i,k} u_{k-i},
\label{eq:yhat}
\end{equation}
where  
\begin{gather}
   y_{-\hat n}=\cdots= y_{-1}=0,\\ u_{-\hat n}=\cdots=u_{-1}=0. 
\end{gather}
%
It follows that, for all $k \ge0$,  \eqref{eq:yhat} can be rewritten as 
\begin{equation}
    \hat y_k = \phi_k \theta_k,
    \label{eq:yhat_phi}
\end{equation}
where
\begin{align}
     %
     \theta_k \isdef & \ \matl \theta_{F_k}^{\rm T} & \theta_{G_k}^{\rm T} \matr^{\rm T} \in\BBR^{\hat np(m+p)},\\
     \theta_{F_k} \isdef & \ {\rm vec}\matl  \hat{F}_{1,k}&\cdots& \hat{F}_{\hat n,k} \matr \in\BBR^{\hat n p^2}, \\
     \theta_{G_k} \isdef & \ {\rm vec}\matl  \hat{G}_{1,k}&\cdots& \hat{G}_{\hat n,k} \matr \in\BBR^{\hat n pm}, \\
     \phi_k \isdef & \matl -  y_{k-1}^{\rm T}&\cdots&- y_{k-\hat n}^{\rm T}&u_{k-1}^{\rm T}&\cdots& u_{k-\hat n}^{\rm T}\matr\otimes I_p \nn \\ &\in\BBR^{p\times \hat np(m+p)}.
\label{eq:phi_kkka}
 \end{align}

To derive the update equations for $\theta_k$, for all $k\ge 0$, define $e_k\colon\BBR^{\hat np(m+p)}\to\BBR^p$ by
\begin{equation}
    e_k(\bar \theta) \isdef y_k - \phi_k \bar \theta,
    \label{eq:ekkea}
\end{equation}
where $\bar \theta\in\BBR^{\hat np(m+p)}.$ 
Using  \eqref{eq:yhat_phi}, the \textit{identification error} at step $k$ is given by
\begin{equation}
 e_k(\theta_k) = y_k-\hat y_k.  
\end{equation}
For all $k\ge 0$, the RLS cumulative cost $J_k\colon\BBR^{\hat np(m+p)}\to[0,\infty)$ is defined by \cite{islam2019recursive,adamRLS2020}
\begin{equation}
J_k(\bar \theta) \isdef \sum_{i=0}^k \frac{\rho_i}{\rho_k} e_i^{\rm T}(\bar \theta) e_i(\bar \theta) + \frac{1}{\rho_k} (\bar\theta -\theta_0)^{\rm T} P_0^{-1}(\bar\theta-\theta_0),
\label{Jkdefn}
\end{equation}
where $P_0\in\BBR^{\hat np(m+p)\times \hat np(m+p)}$ is  positive definite, $\theta_0\in\BBR^{\hat n p(m+p)}$ is the initial estimate of the coefficient vector, and, for all $i\ge 0,$
\begin{equation}
  \rho_i \isdef \prod_{j=0}^i \lambda_j^{-1}.  
\end{equation}
For all $j\ge 0$, the parameter $\lambda_j\in(0,1]$ is the forgetting factor defined by $\lambda_j\isdef\beta_j^{-1}$, where
\begin{equation}
 \beta_j \isdef \begin{cases}
     1, & j<\tau_\rmd,\\
     1 + \eta \bar{\beta}_j,& j\ge \tau_\rmd,
 \end{cases}    
\end{equation}
\footnotesize
\begin{equation}
    \bar{\beta}_j \isdef g(e_{j-\tau_\rmd}(\theta_{j-\tau_\rmd}),\hdots,e_j(\theta_j)) \textbf{1}\big(g(e_{j-\tau_\rmd}(\theta_{j-\tau_\rmd}),\hdots,e_j(\theta_j))\big),
\end{equation}
\normalsize
and  $\tau_\rmd> p$, $\eta>0$,  $\textbf{1}\colon \BBR\to\{0,1\}$ is the unit step function, and $g$ is a function of past RLS identification errors which depends on the chosen VRF method \cite{RileyVRFACC26}.

Finally, for all $k\ge0$, the unique global minimizer of $J_k$ is given by \cite{islam2019recursive}
\begin{equation}
    \theta_{k+1} = \theta_k +P_{k+1} \phi_k^{\rm T} (y_k - \phi_k \theta_k),
\end{equation}
where 
\begin{align}
  P_{k+1} &\isdef  \beta_k P_k - \beta_k P_k \phi_k^{\rm T} (\tfrac{1}{\beta_k}I_p + \phi_k  P_k \phi_k^{\rm T})^{-1} \phi_k  P_k,
\end{align}
and $P_0$ is the performance-regularization weighting in \eqref{Jkdefn}.
Additional details concerning RLS with forgetting based on the F-distribution are given in \cite{mohseni2022recursive}.


\subsection{Input-Output Model and the Block Observable Canonical Form} \label{subsec:bocf}

Considering the estimate $\hat y_k$ of $y_k$ given by \eqref{eq:yhat}, it follows that, for all $k\ge0,$
\begin{equation}
y_{k} \approx -\sum_{i=1}^{\hat n}  \hat{F}_{i,k}   y_{k-i} + \sum_{i=1}^{\hat n} {\hat{G}}_{i,k} u_{k-i}.
\label{eq:ykapp}
\end{equation}
Viewing \eqref{eq:ykapp} as an equality, it follows that, for all $k\ge 0,$ the BOCF state-space realization of \eqref{eq:ykapp} is given by 
\begin{align}
\hat{x}_{k+1} &=   \hat{A}_{k}  \hat{x}_{k} +  \hat{B}_{k} u_k,\label{eq:xmssAB}\\
y_{k} &=  \hat{C}   \hat{x}_{k}, \label{eq:yhatCxm}
\end{align}
where
\begin{gather}
 \hat{A}_{k} \isdef \matl - \hat{F}_{1,k+1} & I_p & \cdots & \cdots & 0_{p\times p}\\
- \hat{F}_{2,k+1} & 0_{p\times p} & \ddots & & \vdots\\
\vdots & {\vdots} & \ddots & \ddots & 0_{p\times p} \\
\vdots & \vdots &  & \ddots & I_p\\
- \hat{F}_{\hat n,k+1} & 0_{p\times p} & \cdots &\cdots & 0_{p\times p}
\matr\in\BBR^{\hat np\times \hat n p},\label{eq:ABBA_1}
\end{gather}
\begin{gather}
    \hat{C} \isdef \matl I_p & 0_{p\times p} & \cdots & 0_{p\times p} \matr\in\BBR^{p\times \hat n p},
  \label{eq:cmmx}
\end{gather}
\begin{gather}
\hat{B}_{k}\isdef \matl  \hat{G}_{1,k+1}^{\rm T} &
 \hat{G}_{2,k+1}^{\rm T}&
\cdots&
 \hat{G}_{\hat n,k+1}^{\rm T}
\matr^{\rm T} \in\BBR^{\hat n p \times m},\label{eq:ABBA_2}
\end{gather}
and 
\begin{equation}
    \hat{x}_{k} \isdef \matl \hat{x}_{k(1)} & \cdots & \hat{x}_{k(\hat n)}\matr^{\rm T} \in\BBR^{\hat n p},
    \label{eq:xmkkx}
\end{equation}
where
%
\begin{align}
 \hat{x}_{k(1)} \isdef  y_{k},
\label{eq:x1kk}
\end{align}
and, for all $j=2,\ldots,\hat n,$
\small
\begin{align}
 \hat{x}_{k(j)} \isdef & -\sum_{i=1}^{\hat n -j +1}  \hat{F}_{i+j-1,k+1}  y_{k-i} 
 + \sum_{i=1}^{\hat n -j+1}  \hat{G}_{i+j-1,k+1} u_{k-i}.
 \label{eq:xnkk}
\end{align}
\normalsize
Note that multiplying both sides of \eqref{eq:xmssAB} by $\hat{C}$ and using \eqref{eq:yhatCxm}--\eqref{eq:xnkk} implies that, for all $k\ge 0,$
\begin{align}
     y_{k+1}&=\hat{C} \hat{x}_{k+1}\nn\\
     &= \hat{C}(\hat{A}_{k}  \hat{x}_{k} +  \hat{B}_{k} u_k)\nn\\
    &=-\hat{F}_{1,k+1}  \hat{x}_{k(1)} + \hat{x}_{k(2)} + \hat{G}_{1,k+1} u_k \nn\\
    &=-\hat{F}_{1,k+1}  y_{k}  -\sum_{i=1}^{\hat n -1}  \hat{F}_{i+1,k+1}  y_{k-i} \nn\\
    &\quad + \sum_{i=1}^{\hat n -1}  \hat{G}_{i+1,k+1} u_{k-i}+\hat{G}_{1,k+1} u_k \nn\\
    &=  -\sum_{i=1}^{\hat n }  \hat{F}_{i,k+1}  y_{k+1-i} + \sum_{i=1}^{\hat n }  \hat{G}_{i,k+1} u_{k+1-i},
\end{align}
which is approximately equivalent to \eqref{eq:ykapp} with $k$ in \eqref{eq:ykapp} replaced by $k+1$.


\vspace{-0.05in}
\subsection{Model Predictive Control (MPC)} \label{subsec:MPC}

Let $\ell\ge 1$ be the horizon and, for all $k\ge0$ and  $i\in\{1,\ldots,\ell\},$ let $\hat{x}_{k|i}\in\BBR^{\hat n p}$ be the $i$-step predicted state, $y_{k|i}\in\BBR^p$ be the $i$-step predicted output, and $u_{k|i}\in\BBR^m$ be the $i$-step predicted control.
Then, the $\ell$-step predicted output of \eqref{eq:yhatCxm} for a sequence of $\ell$ future controls is given by
\begin{align}
    Y_{\ell, k|1} = \Gamma_{\ell, k} \hat{x}_{k|1} + T_{\ell, k} U_{\ell, k|1},
\end{align}
where
\begin{align}
    Y_{\ell, k|1} \isdef \begin{bmatrix} y_{k|1} \\ \vdots \\ y_{k|\ell}  \end{bmatrix} \in \BBR^{\ell p}, \quad
    U_{\ell, k|1} \isdef \begin{bmatrix} u_{k|1} \\ \vdots \\ u_{k|\ell}  \end{bmatrix} \in \BBR^{\ell m}, 
\end{align}
%
%
\begin{equation}
    \Gamma_{\ell, k} \isdef \begin{bmatrix} \hat{C}^{\rm T} & (\hat{C} \hat{A}_{k})^{\rm T} & \cdots & (\hat{C} \hat{A}_{k}^{\ell - 1})^{\rm T} \end{bmatrix}^{\rm T} \in \BBR^{\ell p \times \hat{n} p},
\end{equation}
\small
\begin{align}
    T_{\ell, k} &\isdef
    \matl
    0_{p \times m} & \cdots & \cdots & \cdots & \cdots & 0_{p\times m} \\
    H_{k,1} & 0_{p \times m} & \cdots & \cdots & \cdots & 0_{p\times m} \\
    H_{k,2} & H_{k,1} & 0_{p \times m} & \cdots  & \cdots & 0_{p\times m} \\ 
    H_{k,3} & H_{k,2} & H_{k,1} & 0_{p \times m}  & \cdots & 0_{p\times m} \\
    \vdots & \vdots & \vdots & \ddots & \ddots & 0_{p\times m} \\
    H_{k,\ell-1} & H_{k,\ell-2} & H_{k,\ell-3} & \cdots & H_{k,1} & 0_{p \times m}
    \matr \nn \\
    & \in \BBR^{\ell p \times \ell m},
\end{align}
\normalsize
where, for all $i=1,\ldots,\ell-1,$ $H_{k,i} \isdef \hat{C} \hat{A}_{k}^{i-1} \hat{B}_{k} \in \BBR^{p \times m}$.

Let $\mathcal{R}_{\ell,k} \isdef \begin{bmatrix} r_{k+1}^{\rm T} \ \cdots \ r_{k+\ell}^{\rm T} \end{bmatrix}^{\rm T} \in \BBR^{\ell p_\rmt}$ be a vector composed of $\ell$ future commands,
let $y_{{\rm t},k|i} \isdef C_{\rm t} y_{k|i} \in\BBR^{p_{\rm t}}$ be the $i$-step predicted command-following output, where $C_{{\rm t}} \in \mathbb{R}^{p_{{\rm t}}\times p}$ is the tracking output selection matrix,
let $Y_{\rmt, \ell , k|1} \isdef \matl y_{\rmt, k|1}^{\rm T} & \cdots & y_{\rmt, k|\ell}^{\rm T} \matr^{\rm T} = C_{\rmt,\ell} Y_{\ell, k|1}\in \BBR^{\ell p_\rmt},$ where $C_{\rmt,\ell} \isdef I_\ell \otimes C_\rmt \in \BBR^{\ell p_\rmt \times \ell p},$
and define
%
%
\begin{align}
    \Delta U_{\ell, k|1} &\isdef 
    \matl
     \Delta u_{k,1}^{\rm T}   &  \Delta u_{k,2}^{\rm T}   & \cdots &  \Delta u_{k,\ell}^{\rm T}   \matr^{\rm T} \in \BBR^{\ell m },
\end{align}
where $\Delta u_{k,1} \isdef u_{k|1}-u_k$ and $\Delta u_{k,i} \isdef u_{k|i} - u_{k|i-1}$ for all $i = 2, \ldots, \ell$.
Then, the receding horizon optimization problem is given by
\begin{align}
    \min_{U_{\ell,k|1}} \left(Y_{\rmt, \ell, k|1} - \mathcal{R}_{\ell,k}\right)^{\rm T} & Q \left(Y_{\rmt, \ell, k|1} - \mathcal{R}_{\ell,k}\right) \nn \\ &\quad + \Delta U_{\ell, k|1}^{\rm T} R \Delta U_{\ell, k|1},
\end{align}
subject to
\begin{gather}
U_{\min} \leq U_{\ell, k|1} \leq U_{\max}, \\
\Delta U_{\min} \leq \Delta U_{\ell, k|1} \leq \Delta U_{\max},
\end{gather}
where $Q \triangleq \matl \bar{Q} & 0_{(\ell-1)p_\text{t} \times p_\text{t}} \\ 0_{p_\text{t} \times (\ell-1)p_\text{t}} & \bar{P} \matr \in \mathbb{R}^{\ell p_\text{t} \times \ell p_\text{t}}$ is the positive-definite output weighting, $\bar{Q} \in \mathbb{R}^{(\ell -1) p_\text{t} \times (\ell -1) p_\text{t}}$ is the positive-definite cost-to-go output weighting, $\bar{P} \in \mathbb{R}^{p_\text{t} \times p_\text{t}}$ is the positive-definite terminal output weighting,
$R \in \BBR^{\ell m \times \ell m}$ is the positive definite control move-size weight, $U_{\min} \isdef 1_{\ell } \otimes u_{\min} \in \BBR^{\ell m}$, $U_{\max} \isdef 1_{\ell } \otimes u_{\max} \in \BBR^{\ell m}$, $\Delta U_{\min} \isdef 1_{\ell } \otimes \Delta u_{\min} \in \BBR^{\ell m}$, and $\Delta U_{\max} \isdef 1_{\ell } \otimes \Delta u_{\max} \in \BBR^{\ell m}$.

In summary, at each time step, online identification is performed to find input-output model coefficients $\theta_{k+1}$, which are then used to form the state space realization $(\hat{A}_{k}, \hat{B}_{k}, \hat{C})$.
The state-space realization is then used in a receding horizon optimization problem to obtain the $\ell$-step controls $U_{\ell, k|1}.$
The control input for the next step is then given by $u_{k|1}$, and the remaining components of $U_{\ell, k|1}$ are discarded.
To ensure efficient computation, the optimization is performed using the dual-gradient projection algorithm described in \cite[pp. 489,490]{NoceWrig06} and programmed in C++ to run on the air vehicle’s onboard computer.

\section{Fixed-Wing PCAC Autopilot Architecture}\label{sec:Arch}

\begin{figure} [h!]
    \centering
    \resizebox{0.9\columnwidth}{!}{%
    \includegraphics{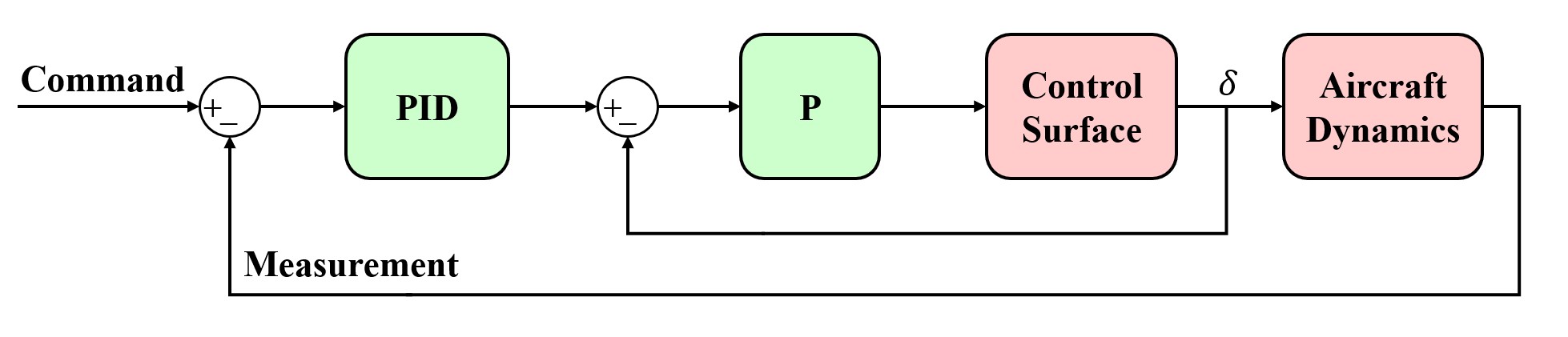}
    }
    \caption{Block diagram of traditional nested PID/P controllers for autopilot applications, where $\delta$ represents a control-surface deflection.
    }
    \label{Autopilot_Trad_BD}
\end{figure}

In this section, the autopilot architecture implemented in the ArduPlane flight stack is described.
Conventional autopilot control architectures consist of an inner-outer loop configuration as depicted by Figure \ref{Autopilot_Trad_BD}, with nested P and PID controllers.
Multiple of these configurations are used to generate control deflections to achieve trajectory command following.

\begin{figure} [h!]
    \centering
    \resizebox{0.9\columnwidth}{!}{%
    \includegraphics{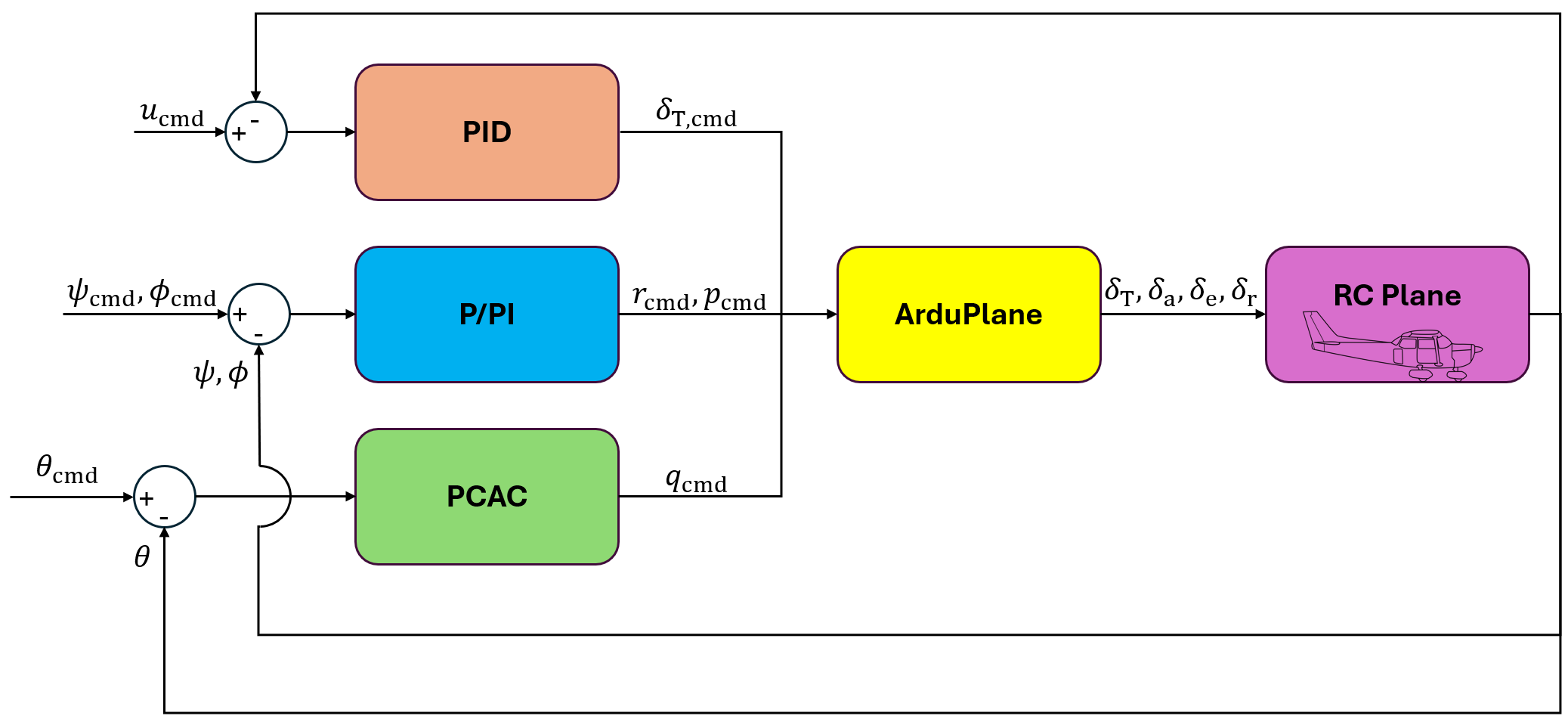}
    }
    \caption{Block diagram of PCAC implemented into the outer longitudinal loop of the conventional architecture.
    }
    \label{Autopilot_BD}
\end{figure}

In this paper we propose and demonstrate
the replacement of the outer-loop architecture for longitudinal control with a single PCAC controller. 
In particular, the PI controller from pitch angle to pitch rate was replaced with a single PCAC instance, while the outer-loop fixed gain controllers for airspeed, roll, and yaw remain unchanged, as depicted in Figure \ref{Autopilot_BD}.

\section{Suspended Fixed-Wing Flight Testing}

\begin{figure} [h!]
    \centering
    \resizebox{0.9\columnwidth}{!}{%
    \includegraphics{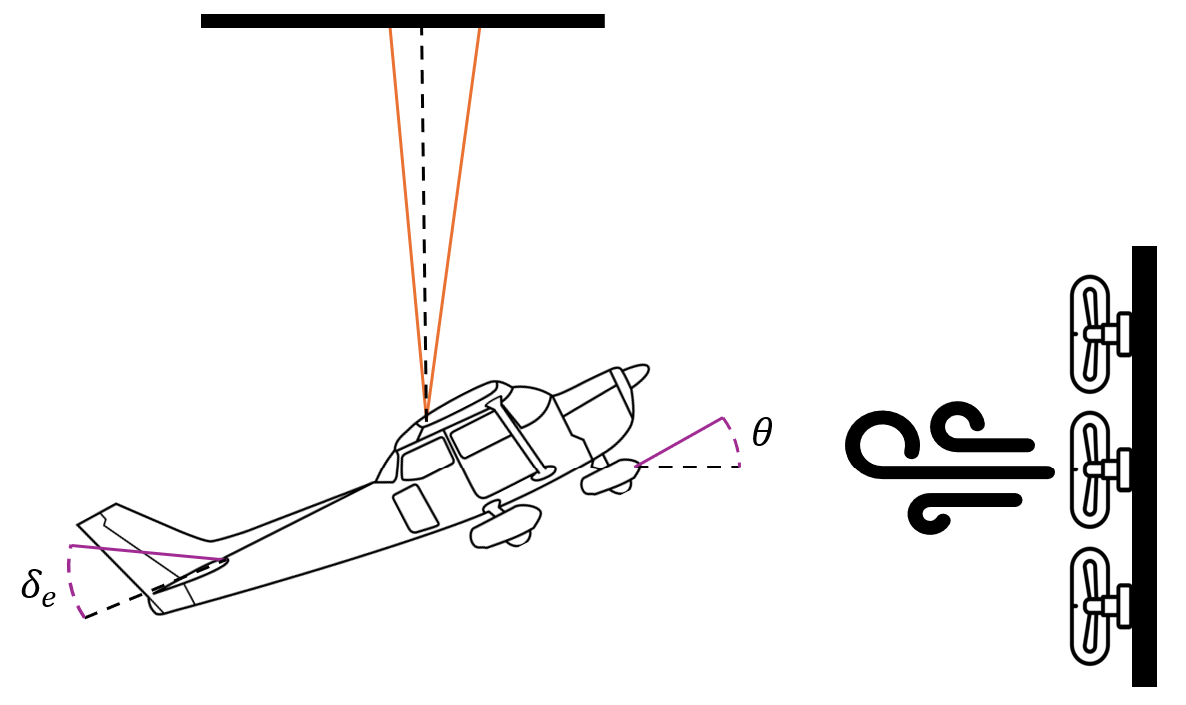}
    }
    \caption{Illustration of RC plane suspension with wind wall.
    }
    \label{Suspension_DG}
\end{figure}

In this section, we perform a preliminary investigation into the ability of PCAC in the proposed architecture from Section \ref{sec:Arch} to successfully perform pitch-angle command following in a controlled setting.
In particular, the remote control (RC) fixed-wing vehicle is suspended at approximately quarter chord as depicted in Figure \ref{Suspension_DG}.
From there, a wind wall with the capability of producing an airspeed approximately equal to that of the airframe with 50\% throttle was placed at a fuselage's length from the airframe. 
All other axes were fixed such that no other rotational or translational degrees of freedom were available for the airframe other than rotation about the pitching axis.

Two separate sets of reference commands for pitch angle were given to PCAC.
Namely, setpoint, or step, commands and harmonic, or sinusoidal, commands.

\subsection{Setpoint Command Following}\label{sect:sus_set}

\begin{figure} [h!]
    \centering
    \resizebox{0.9\columnwidth}{!}{%
    \includegraphics{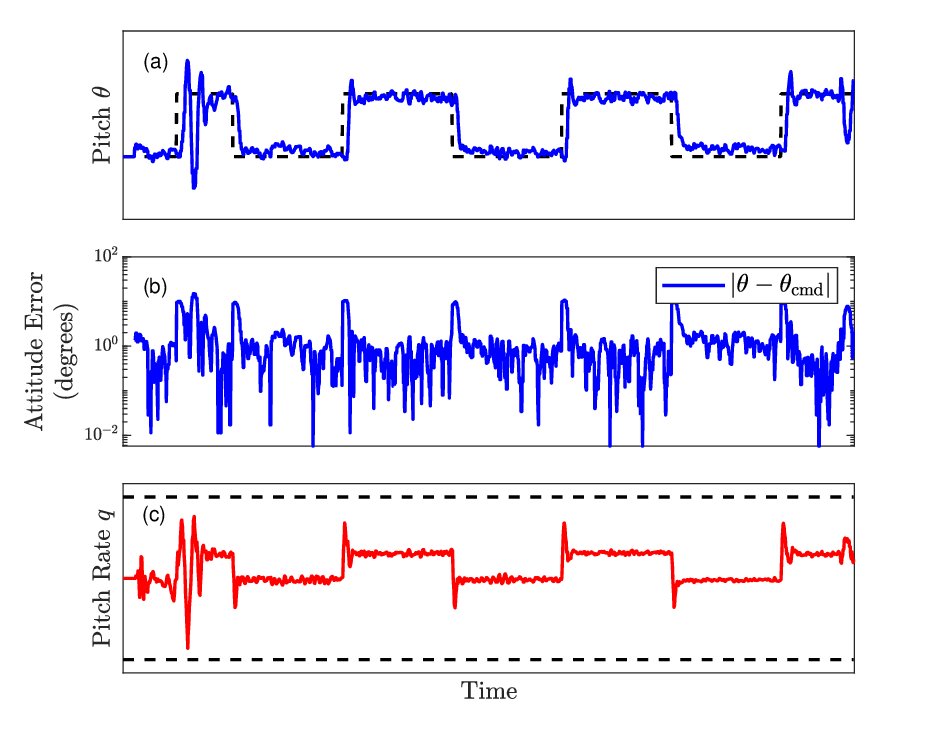}
    }
    \caption{PCAC pitch-angle setpoint command following with a wind wall.
    (a) shows the commanded (black) and measured (blue) pitch angle.
    (b) shows the error between the measured and commanded pitch angle.
    (c) shows the PCAC generated pitch rate command.
    }
    \label{Step_Sus}
\end{figure}

\begin{figure} [h!]
    \centering
    \resizebox{0.9\columnwidth}{!}{%
    \includegraphics{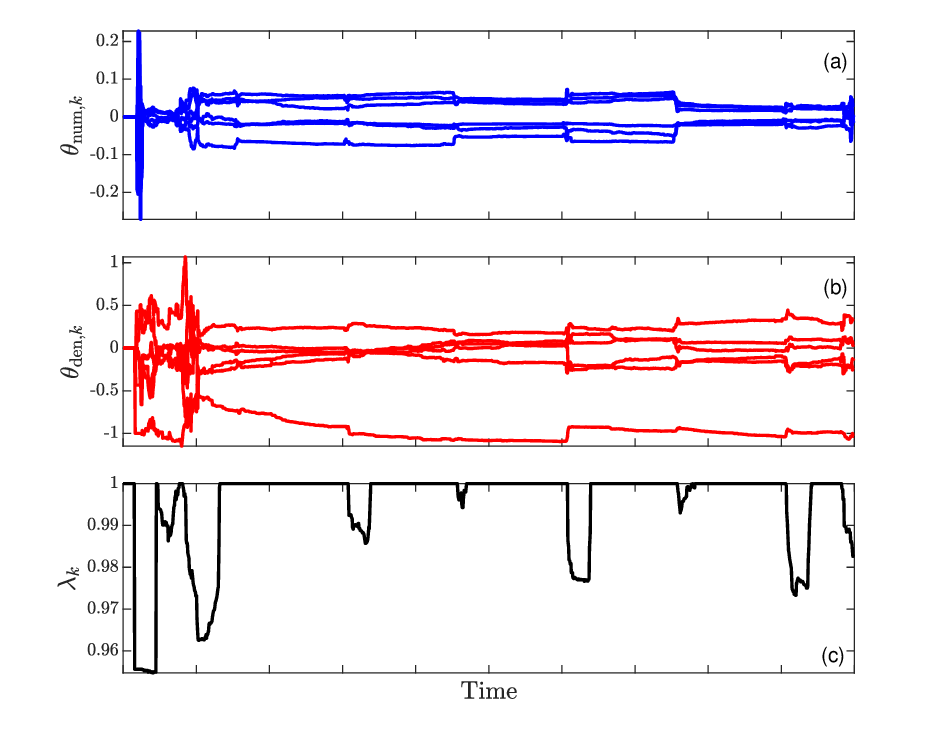}
    }
    \caption{RLS estimated coefficients and VRF factor for pitch-angle setpoint command following with a wind wall.
    (a) shows the estimated input coefficients.
    (b) shows the estimated output coefficients.
    (c) shows the calculated VRF factor.
    }
    \label{Step_Sus_ID}
\end{figure}

In this example, we investigate the performance of PCAC for pitch-angle setpoint command following using pitch rate.
Figure \ref{Step_Sus} illustrates PCAC's successful setpoint command following with an initial transient during learning.
Figure \ref{Step_Sus_ID} shows the RLS estimated coefficients and VRF factor for setpoint command following.

\subsection{Sinusoid Command Following}\label{sect:sus_sine}

\begin{figure} [h!]
    \centering
    \resizebox{0.9\columnwidth}{!}{%
    \includegraphics{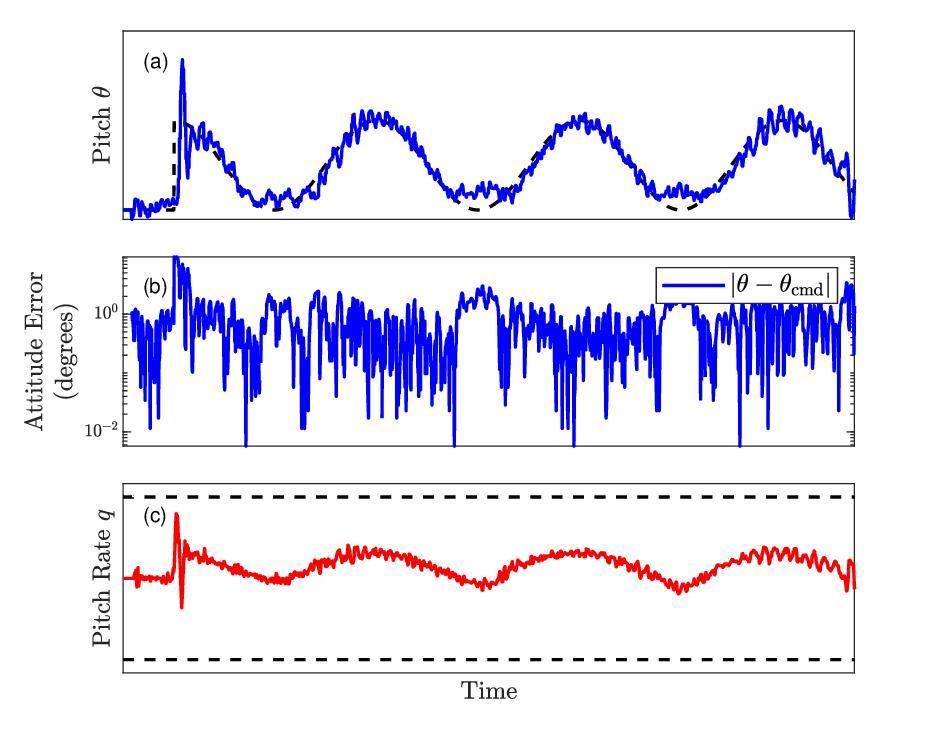}
    }
    \caption{PCAC pitch-angle sinusoid command following with a wind wall.
    (a) shows the commanded (black) and measured (blue) pitch angle.
    (b) shows the error between the measured and commanded pitch angle.
    (c) shows the PCAC generated pitch rate command.
    }
    \label{Sine_Sus}
\end{figure}

\begin{figure} [h!]
    \centering
    \resizebox{0.9\columnwidth}{!}{%
    \includegraphics{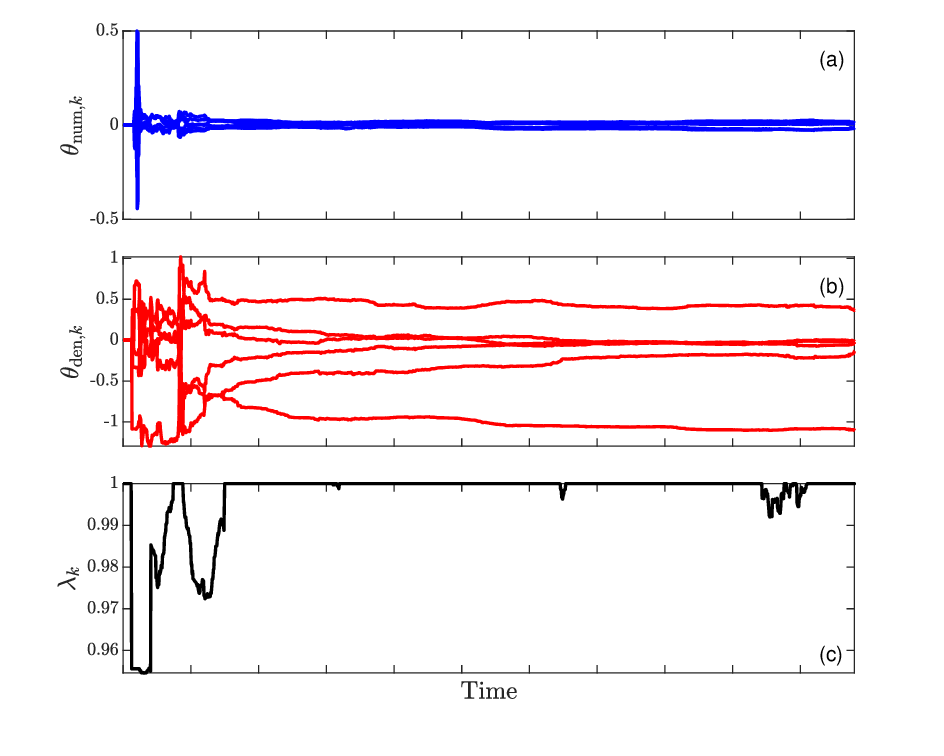}
    }
    \caption{RLS estimated coefficients and VRF factor for pitch-angle sinusoid command following with a wind wall.
    (a) shows the estimated input coefficients.
    (b) shows the estimated output coefficients.
    (c) shows the calculated VRF factor.
    }
    \label{Sine_Sus_ID}
\end{figure}

In this example, we investigate the performance of PCAC for pitch-angle sinusoid command following using pitch rate.
Figure \ref{Sine_Sus} illustrates PCAC's successful setpoint command following with an initial transient during learning.
Figure \ref{Sine_Sus_ID} shows the RLS estimated coefficients and VRF factor for sinusoid command following.

\section{Outdoor Fixed-Wing Flight Testing}

In this section, we investigate the ability of PCAC in the proposed architecture from Section \ref{sec:Arch} to successfully perform pitch-angle command following in an outdoor setting. 
In particular, the RC fixed-wing vehicle was took off manually and PCAC was switched on mid flight with a preset pitch-angle trajectory given to PCAC at the instant PCAC was activated.
Moreover, unlike the previous section, a fixed-gain controller was added for roll stabilization.

\subsection{Setpoint Command Following}

\begin{figure} [h!]
    \centering
    \resizebox{0.9\columnwidth}{!}{%
    \includegraphics{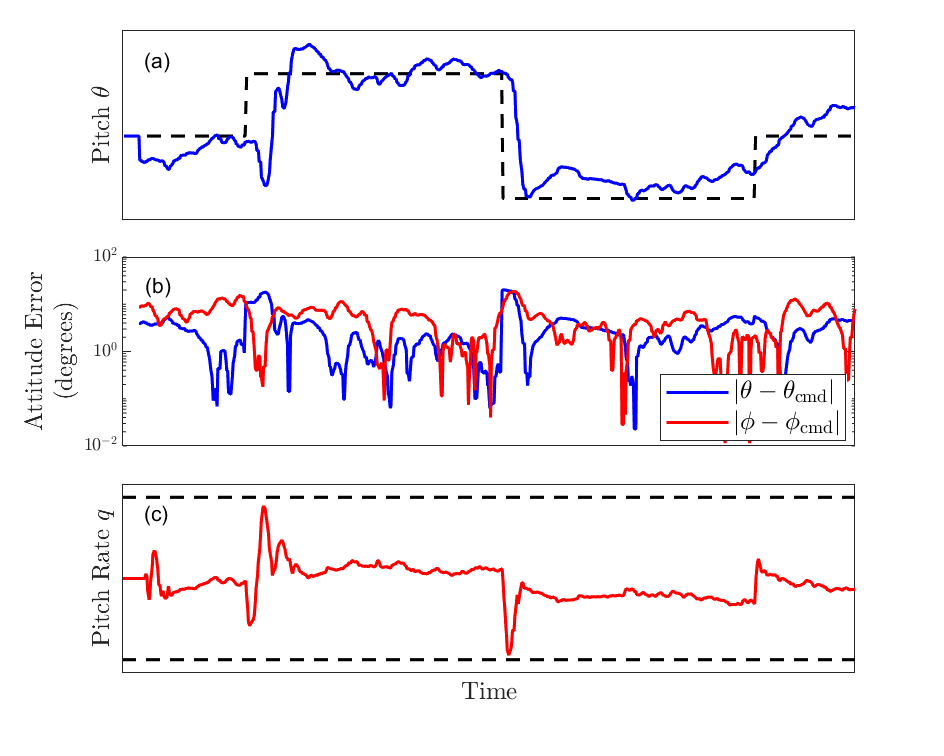}
    }
    \caption{PCAC pitch-angle setpoint command following outdoors.
    (a) shows the commanded (black) and measured (blue) pitch angle.
    (b) shows the error between the measured and commanded pitch angle (blue) and roll angle (red).
    (c) shows the PCAC generated pitch rate command.
    }
    \label{Step_FW}
\end{figure}

\begin{figure} [h!]
    \centering
    \resizebox{0.9\columnwidth}{!}{%
    \includegraphics{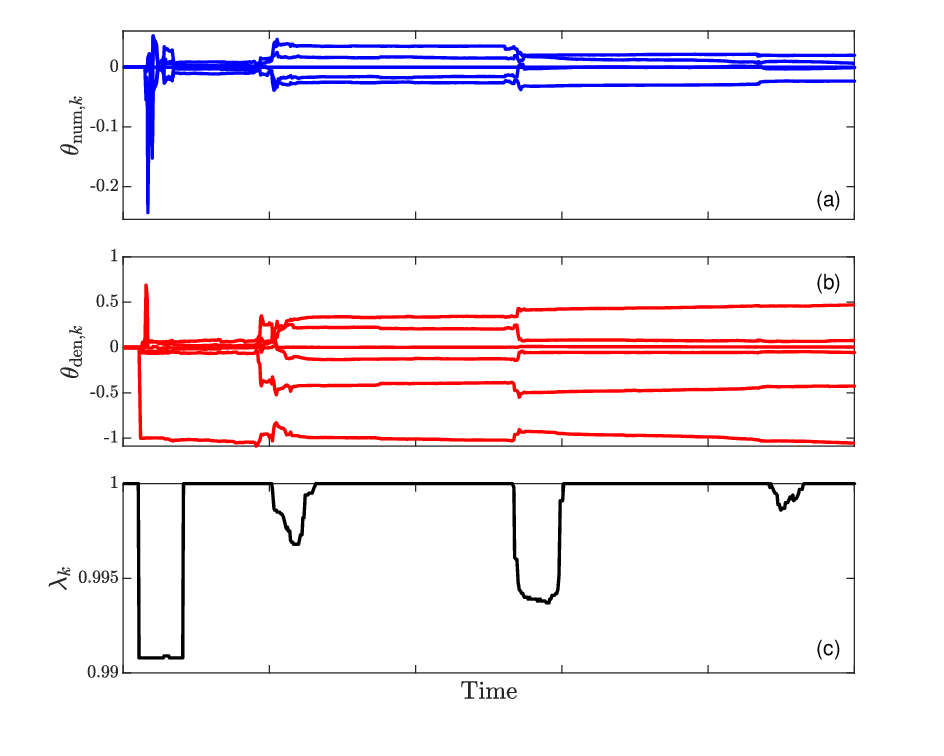}
    }
    \caption{RLS estimated coefficients and VRF factor for pitch-angle setpoint command following outdoors.
    (a) shows the estimated input coefficients.
    (b) shows the estimated output coefficients.
    (c) shows the calculated VRF factor.
    }
    \label{Step_FW_ID}
\end{figure}

In this example, we reconsider the pitch-angle setpoint command following problem using pitch rate like in Section \ref{sect:sus_set}.
Unlike the previous section, the period of the square waves were doubled to allow for a reasonable settling time outside.
Figure \ref{Step_FW} illustrates PCAC's successful setpoint command following with an initial transient at the start of the PCAC activation. 
Figure \ref{Step_FW_ID} shows the RLS estimated coefficients and VRF factor for the outdoor setpoint command following.

\subsection{Sinusoid Command Following}

\begin{figure} [h!]
    \centering
    \resizebox{0.9\columnwidth}{!}{%
    \includegraphics{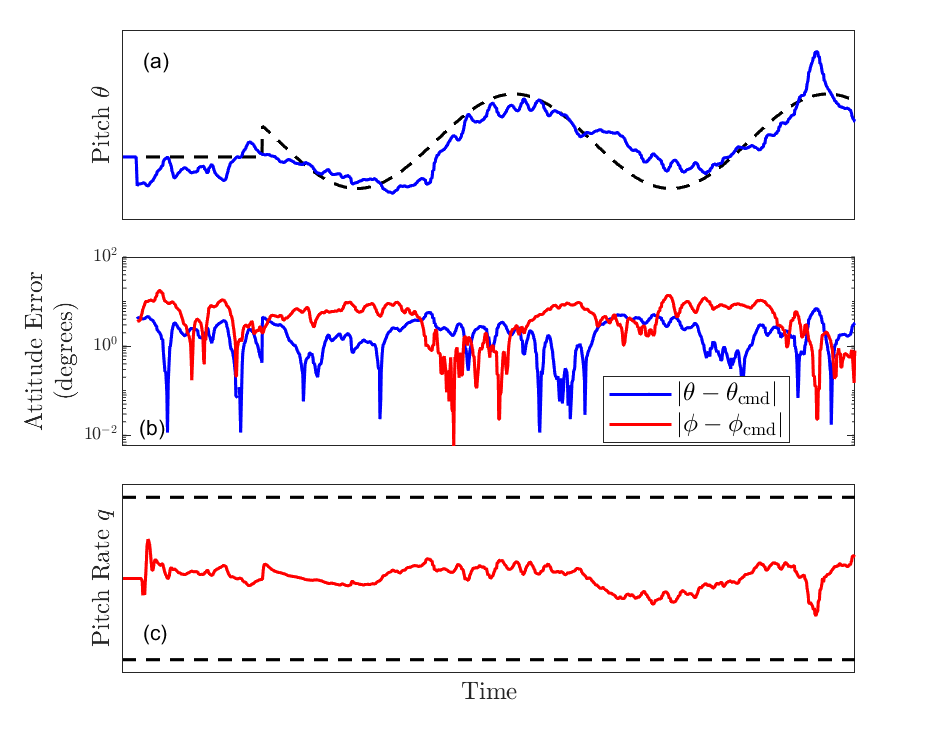}
    }
    \caption{PCAC pitch-angle sinusoidal command following outdoors.
    (a) shows the commanded (black) and measured (blue) pitch angle.
    (b) shows the error between the measured and commanded pitch angle (blue) and roll angle (red).
    (c) shows the PCAC generated pitch rate command.
    }
    \label{Sine_FW}
\end{figure}

\begin{figure} [h!]
    \centering
    \resizebox{0.9\columnwidth}{!}{%
    \includegraphics{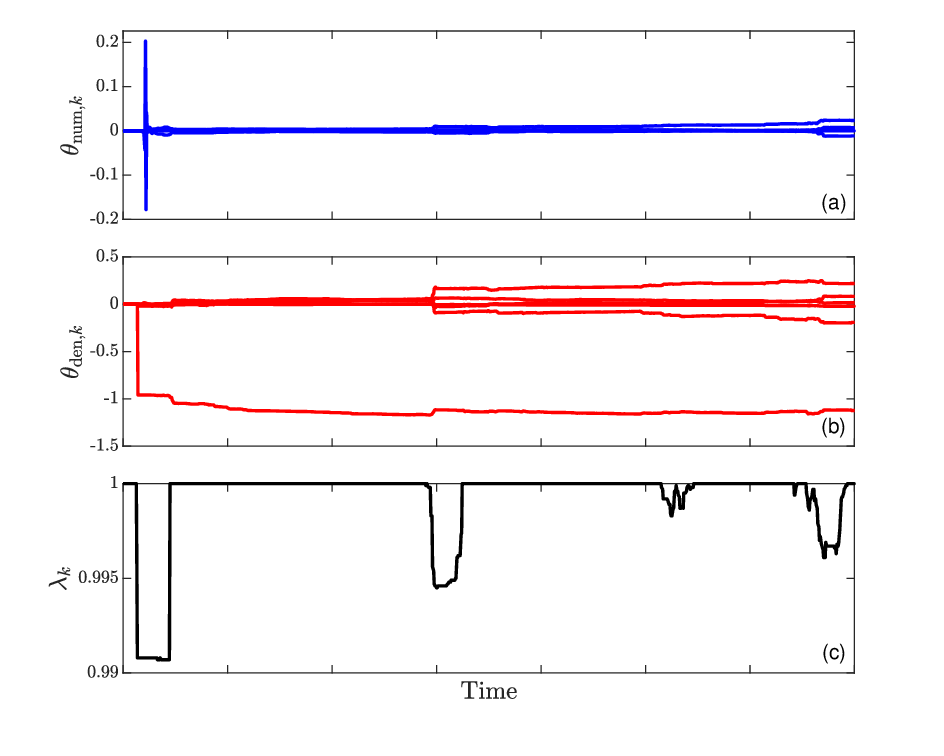}
    }
    \caption{RLS estimated coefficients and VRF factor for pitch-angle sinusoidal command following outdoors.
    (a) shows the estimated input coefficients.
    (b) shows the estimated output coefficients.
    (c) shows the calculated VRF factor.
    }
    \label{Sine_FW_ID}
\end{figure}

In this example, we reconsider the sinusoidal pitch-angle command following problem using pitch rate like in Section \ref{sect:sus_sine}.
Like the square wave for the previous example, the period of the sinusoidal command was double to allow for a reasonable settling time outside.
Figure \ref{Sine_FW} illustrates PCAC's successful sinusoidal command following outdoors.
Figure \ref{Sine_FW_ID} shows the RLS estimated coefficients and VRF factor for the outdoor sinusoidal command following.

\section{Conclusions}

For autonomous control of aircraft with unmodeled aerodynamics, this paper proposed an autopilot based on predictive cost adaptive control (PCAC), which is an indirect adaptive control extension of model predictive control, and tested it experimentally on a small, remote control (RC) fixed-wing plane both indoors and outdoors.
PCAC uses recursive least squares (RLS) with variable-rate forgetting for online, closed-loop system identification, and receding-horizon optimization based on quadratic programming.
Output feedback is facilitated by using the block-observable canonical form realization, whose state is known exactly at each step.
This technique is demonstrated experimentally for longitudinal control in a suspended test indoors with a wind wall and outdoors.
In both cases, the adaptive autopilot is able to follow pitch angle over a range of operation.

The ability of PCAC to operate as an adaptive autopilot without aerodynamic modeling has useful implications in practice.
First and foremost, this technique can mitigate the need for  wind tunnel testing.
Second, it eliminates the need for gain scheduling, loop shaping, and dynamic inversion.
Finally, PCAC can be used to accelerate the expensive and time-consuming aircraft/autopilot design cycle.
This potential will be investigated more in future research through implementation in all six degrees of freedom.

\section*{Acknowledgements}
This work was supported by the Maritime Autonomous Guidance-Navigation-Control Intelligent Coupled systems (MAGIC) lab within the Naval Air Warfare Center Aircraft Division (NAWCAD) at Patuxent River, Maryland.

\bibliographystyle{IEEEtran}
\bibliography{bib_paper,bib2,bib3}

@article{adamRLS2020,
  title={{Convergence and Consistency of Recursive Least Squares with Variable-Rate Forgetting}},
  author={Bruce, Adam L and Goel, Ankit and Bernstein, Dennis S},
  journal={Automatica},
  volume={119},
  pages={109052},
  year={2020}
}

@article{ankitRLS2020,
  title={Recursive Least Squares With Variable-Direction Forgetting: Compensating for the Loss of Persistency},
  author={Goel, Ankit and Bruce, Adam L and Bernstein, Dennis S},
  journal={IEEE Contr. Sys. Mag.},
  volume={40},
  number={4},
  pages={80--102},
  year={2020}
}

@book{filatov,
  title={{Adaptive Dual Control: Theory and Applications}},
  author={N. M. Filatov and H. Unbehauen},
  year={2004},
  publisher={Springer}
}

@ARTICLE{feldbaum,
  author = {A. A. Feldbaum},
  title = {{Dual Control Theory, Parts I and II}},
  journal = {Autom. Rem. Contr.},
  year = {1961},
  volume = {21},
  pages = {874--880, 1033--1039}
}

@article{forssell1999closed,
  title={Closed-{L}oop {I}dentification {R}evisited},
  author={Forssell, Urban and Ljung, Lennart},
  journal={Automatica},
  volume={35},
  number={7},
  pages={1215--1241},
  year={1999},
  publisher={Elsevier}
}

@book{kwon2006receding,
  title={Receding Horizon Control: Model Predictive Control for State Models},
  author={Kwon, W.H. and Han, S.H.},
  year={2006},
  publisher={Springer}
}

@book{camacho2013model,
  title={Model Predictive Control},
  author={Camacho, E. F. and Bordons, C.},
  year={2007},
  publisher={Springer},
  doi = {10.1007/978-0-85729-398-5},
  edition = {2}
}

@article{eren2017model,
  title={Model predictive control in aerospace systems: Current state and opportunities},
  author={Eren, Utku and Prach, Anna and Ko{\c{c}}er, Ba{\c{s}}aran Bahad{\i}r and Rakovi{\'c}, Sa{\v{s}}a V and Kayacan, Erdal and A{\c{c}}{\i}kme{\c{s}}e, Beh{\c{c}}et},
  journal={Journal of Guidance, Control, and Dynamics},
  volume={40},
  number={7},
  pages={1541--1566},
  year={2017}, 
  publisher={American Institute of Aeronautics and Astronautics},
  doi={10.2514/1.G002507}
}

@book{MPCbook,
title = {Model Predictive Control: Theory, Computation, and Design},
author = {James B. Rawlings and David Q. Mayne and Moritz M. Diehl},
year = {2020},
publisher = {Nob Hill}
}

@Book{NoceWrig06,
  author    = {Jorge Nocedal and Stephen J. Wright},
  publisher = {Springer},
  title     = {Numerical Optimization},
  year      = {2006},
  address   = {New York, NY, USA},
  edition   = {2e},
}

@INPROCEEDINGS{nimaFTest,
  author={Mohseni, N. and Bernstein, D. S.},
  booktitle={Proc. Amer. Contr. Conf.}, 
  title={Recursive Least Squares with Variable-Rate Forgetting Based on the F-Test}, 
  year={2022},
  pages={3937-3942} }

@inproceedings{rileyScitech2025,
author = {R. J. Richards and J. A. Paredes and D. S. Bernstein},
title = {{Predictive Cost Adaptive Control of Fixed-Wing Aircraft without Prior Modeling}},
booktitle = {Proc. AIAA SciTech Forum},
year = {2025},
note = {{AIAA 2025-2081}} 
}

@INPROCEEDINGS{rileyQCACC2025,
  author={R. J. Richards and J. A. Marshall and Bernstein, D. S.},
  booktitle={Proc. Amer. Contr. Conf.}, 
  title={Experimental Flight Testing a Quadcopter Autopilot Based on Predictive Cost Adaptive Control}, 
  year={2025},
  pages={2471--2476}
  }

@article{aseemF162026JGCD,
  title={Adaptive Flight Control of an F-16 Without Prior Modeling},
  author={S. A. U. Islam and D. S. Bernstein},
  journal={AIAA J. Guid. Contr. Dyn.},
  volume={49},
  pages={4--21},
  year={2026}
}

@INPROCEEDINGS{PCACRijkeACC2025,
  author={J. A. Paredes and Bernstein, D. S.},
  booktitle={Proc. Amer. Contr. Conf.}, 
  title={Experimental Application of Predictive Cost Adaptive Control to Thermoacoustic Oscillations in a Rijke Tube with Unknown Input Delay}, 
  year={2025},
  pages={1864--1869}
  }

@article{waardeinform,
  title={Data informativity: a new perspective on data-driven analysis and control},
  author={H. J. van Waarde and J. Eising and H. L. Trentelman and M. K. Camlibel},
  journal={IEEE Trans. Autom. Contr.},
  volume={65},
  number={11},
  pages={4753--4768},
  year={2020}
}

@article{allgowerlearning2022,
  title={Guaranteed Closed-Loop Learning in Model Predictive Control},
  author={R. Soloperto and M. A. Müller and F. Allgower},
  journal={IEEE Trans. Autom. Contr.},
  pages={991--1006},
  year={2022},
  volume = {68}
}

@article{MoonClark,
      title={{The Recursive Generalized Predictive Feedback Control:
Theory and Experiments}},
      author={S.-M. Moon and R. L. Clark and D. G. Cole},
      journal = {J. Sound Vibr.},
      volume = {279},
      pages = {171--199},
      year = {1987}
}

@article{islam2019recursive,
  title={Recursive Least Squares for Real-Time Implementation},
  author={Islam, S. A. U. and Bernstein, D. S.},
  journal={IEEE Contr. Sys. Mag.},
  volume={39},
  number={3},
  pages={82--85},
  year={2019}
}

@article{islamPCAC,
      title={{Predictive Cost Adaptive Control: A Numerical Investigation of Persistency, Consistency, and Exigency}},
      author={T. W. Nguyen and S. A. Ul Islam and D. S. Bernstein and I. V. Kolmanovsky},
      journal = {IEEE Contr. Sys. Mag.},
      volume = {41},
      pages = {64--96},
      month = {December},
      year = {2021}
}

@ARTICLE{mesbahMPCdual2,
  author = {A. Mesbah},
  title = {{Stochastic Model Predictive Control with Active Uncertainty Learning: A Survey on Dual Control}},
  journal = {Ann. Rev. Contr.},
  year = {2018},
  volume = {45},
  pages = {107--117}
}

@article{rezaMSSP,
      title={{A Numerical and Experimental Investigation of Predictive Cost Adaptive Control for Noise and Vibration Suppression}},
      author={M. Kamaldar and N. Mohseni and S. A. U. Islam and D. S. Bernstein},
      journal = {Mech. Sys. Sig. Proc.},
      volume = {221},
      pages = {1--42},
      year = {2024},
      doi ={10.1016/j.ymssp.2024.111711}
}

@INPROCEEDINGS{RileyVRFACC26,
  author={Richards, Riley J. and Vander Schaaf, Jacob C. and Bernstein, Dennis S.},
  booktitle={Proc. Amer. Contr. Conf.}, 
  title={A Numerical Comparison of Variable-Rate-Forgetting Methods for Recursive Least Squares}, 
  year={2026},
  volume={},
  number={},
  pages={2241-2246}
}

@article{ClarkeGPC1,
      title={{Generalized Predictive Control---Part I.  The Basic Algorithm}},
      author={D. W. Clarke and C. Mohtadi and P. S. Tuffs},
      journal = {Automatica},
      volume = {23},
      pages = {137--148},
      year = {1987}
}

@article{ClarkeGPC2,
      title={{Generalized Predictive Control---Part I.  Equations and Interpretations}},
      author={D. W. Clarke and C. Mohtadi and P. S. Tuffs},
      journal = {Automatica},
      volume = {23},
      pages = {149--160},
      year = {1987}
}

@INPROCEEDINGS{tamACC2021,
  author={Nguyen, T. W. and Kolmanovsky, I. V. and Bernstein, D. S.},
  booktitle={Proc. Amer. Contr. Conf.}, 
  title={Sampled-Data Output-Feedback Model Predictive Control
of Nonlinear Plants Using Online Linear System Identification}, 
  year={2021},
  volume={},
  number={},
  pages={4682--4687 },
  location={New Orleans, LA}
  }

@inproceedings{mohseni2022recursive,
  title={Recursive least squares with variable-rate forgetting based on the {F}-test},
  author={Mohseni, Nima and Bernstein, Dennis S},
  booktitle={Proc. Amer. Contr. Conf.},
  pages={3937--3942},
  year={2022}
}

@article{islam2021data,
  title={{Data-Driven Retrospective Cost Adaptive Control for Flight Control Applications}},
  author={Islam, S. A. U and Nguyen, T. and Kolmanovsky, I. and Bernstein, D. S.},
  journal={J. Guid. Contr. Dyn.},
  volume = {44},
  pages = {1732--1758},
  month = {October},
  year={2021}
}

@article{Ansari2017GTM,
    author  = "A. Ansari and D. S. Bernstein",
    title   = {{R}etrospective {C}ost {A}daptive {C}ontrol of the {G}eneric {T}ransport {M}odel {U}nder {U}ncertainty and {F}ailure},
    journal = {J. Aerospace Information Systems},
    year    = {2017},
    pages   = {123-174},
    volume  = {14},
    number  = {3},
}

@book{hovakimyan2010,
  title={$L_1$ {A}daptive {C}ontrol {T}heory: {G}uaranteed {R}obustness with {F}ast {A}daptation},
  author={Hovakimyan, Naira and Cao, Chengyu},
  year={2010},
  publisher={{SIAM}}
}

@book{Bitmead:90,
   AUTHOR    = {R. Bitmead and M. Gevers and V. Wertz},
   TITLE     = {Adaptive Optimal Control},
   PUBLISHER = {Prentice Hall},
   YEAR      = {1990}  }

@book{Mosca:95,
   AUTHOR    = {E. Mosca},
   TITLE     = {Optimal, Predictive, and Adaptive Control},
   PUBLISHER = {Prentice Hall},
   YEAR      = {1995}  }

@inproceedings{hjalmarsson1994,
    author       = "Hjalmarsson, H{\aa}kan and Gevers, M. and De Bruyne, Franky and Leblond, Juliette",
    title        = "{Identification for Control:
    Closing the Loop Gives More Accurate Controllers}",
    booktitle    = "Proc.  IEEE Conf. Dec. Contr.",
    year         = "1994",
    editor       = "",
    volume       = "",
    number       = "",
    series       = "",
    pages        = "4150-4155",
    address      = "Lake Buena Vista, FL",
    month        = "December",
    organization = "",
    publisher    = "",
    note         = ""
}

@book{tewari2011advanced,
  title={{A}dvanced {C}ontrol of {A}ircraft, {S}pacecraft and {R}ockets},
  author={Tewari, Ashish},
  year={2011},
  publisher={Wiley}
}

@book{lavretsky2012robust,
  title={{R}obust and {A}daptive {C}ontrol: {W}ith {A}erospace {A}pplications},
  author={Lavretsky, Eugene and Wise, Kevin},
  year={2012},
  publisher={Springer}
}

@book{stengel2,
  title={Flight Dynamics},
  author={R. F. Stengel},
  year={2022},
edition = {second},
  publisher={Princeton}
}

\end{document}